\documentclass[reqno,11pt]{amsart}

\usepackage{euscript}
\usepackage{enumerate}
\usepackage{amsmath}
\usepackage{mathrsfs}
\usepackage{mathtools}
\usepackage{verbatim}
\usepackage[initials]{amsrefs}
\usepackage{amssymb}
\usepackage{comment}
\usepackage{color}

\theoremstyle{plain}
\newtheorem{thm}{Theorem}[section]
\newtheorem{prop}[thm]{Proposition}
\newtheorem{cor}[thm]{Corollary}

\newtheorem{lemma}[thm]{Lemma}
\theoremstyle{remark}

\theoremstyle{definition}

\newtheorem{example}[thm]{Example}

\newcommand\Cpx{{\mathbb C}}

\newcommand\Dbb{{\mathbb D}}
\newcommand\Dbbbar{{\overline{\Dbb}}}

\newcommand\Mcal{{\mathcal{M}}}

\newcommand\Nats{{\mathbf N}}

\newcommand\eps{\epsilon}

\newcommand\ginv{{g^{\langle-1\rangle}}}
\newcommand\lambdabar{\overline\lambda}

\newcommand\norm[1]{\ensuremath{\left\vert\left\vert #1 \right\vert\right\vert}}

\newcommand\restrict{{\upharpoonright}}
\newcommand\supp{\operatorname{supp}}

\newcommand\tr{{\mathrm{tr}}}

\newcount\theTime
\newcount\theHour
\newcount\theMinute
\newcount\theMinuteTens
\newcount\theScratch
\theTime=\number\time
\theHour=\theTime
\divide\theHour by 60
\theScratch=\theHour
\multiply\theScratch by 60
\theMinute=\theTime
\advance\theMinute by -\theScratch
\theMinuteTens=\theMinute
\divide\theMinuteTens by 10
\theScratch=\theMinuteTens
\multiply\theScratch by 10
\advance\theMinute by -\theScratch

\def\today{{\number\day\space
 \ifcase\month\or
  January\or February\or March\or April\or May\or June\or
  July\or August\or September\or October\or November\or December\fi
 \space\number\year}}

\begin{document}

\title[]{Free perturbations of a certain s.o.t.-quasinilpotent operator by {R}-diagonal operators}

\author[Dykema]{Ken Dykema}
\address{Ken Dykema, Department of Mathematics, Texas A\&M University, College Station, TX 77843-3368, USA.}
\email{kdykema@math.tamu.edu}

\author[Perales]{Daniel Perales}
\address{Daniel Perales, School of Mathematical and Statistical Sciences, University of Texas Rio Grande Valley, TX, USA.}
\email{daniel.peralesanaya@utrgv.edu}

\author[Zhong]{Ping Zhong}
\address{Ping Zhong, Department of Mathematics, University of Houston, 3551 Cullen Blvd.\ RM 641, Houston, TX 77204-3008, USA}
\email{pzhong@central.uh.edu}


%\keywords{}

\begin{abstract} 
We study the support of the Brown measure and the spectrum of the addition of a circular operator and a certain s.o.t.-quasinilpotent operator freely independent from the circular operator. We give a complete characterization of the cases in which these two sets coincide. We extend some results to the case in which the circular operator is replaced by an $R$-diagonal operator. 
\end{abstract}

\date{\today}

\maketitle

\section{Introduction}
Brown introduced in \cite{Br86} a sort of spectral measure for an arbitrary operator $T$ in a tracial von Neumann algebra $\mathcal{M}$ equipped with a normal, faithful, tracial state $\tau$. This measure, now called Brown measure, is a natural generalization of eigenvalue counting measure for square matrices and spectral measure with respect to $\tau$ for normal operators in $\mathcal{A}$.
Brown showed that the support of the Brown measure $\mu_T$ is always a subset of its spectrum $\sigma(T)$, but
(see 4.10 in~\cite{Br86}) they need not be equal.
We should mention that Brown's construction was more general, encompassing some elements $T$
affliated to semifinite von Neumann algebras;
see also the work of Haagerup and Scultz~\cite{HaagerupSchultz2007} that extended the definition of Brown measure to include a large class
of unbounded operators $T$ affliated to finite von Neumann algebars, though in this paper we consider only bounded operators,
that are elements of a tracial von Neumann algebra.
The Brown measure of an operator $T$ gives important information about the operator.
This is particularly true in
light of Haagerup and Schultz's results~\cite{HaagerupSchultz2009} yielding hyperinvariant subspaces for $T$ that decompose $T$
according to Brown measure.

Haagerup and Schultz also showed in~\cite{HaagerupSchultz2009} that $T$ has Brown measure concentrated at $0$ if and only if
$T$ is what is now called s.o.t.-quasinilpotent, namely, if and only if $((T^*)^nT^n)^{1/2n}$ converges in strong operator topology to $0$.

The distribution of the sum of two free random random variables often obeys some nice regularity properties. Let $c$ be a circular operator and $x$ be an operator in $\mathcal{M}$ that is freely independent from $c$ with respect to $\tau$. In a recent work \cite{Zhong}, the third author investigated a Brown measure formula for $x+c$, generalizing earlier works \cites{Bordenave-Caputo-Chafai-cpam2014, HoZhong2023JEMS} where $x$ is assumed to be self-adjoint or normal. The formula is then used to show that  the Brown measure $\mu_{x+c}$ is absolutely continuous with respect to Lebesgue measure on the complex plane $\mathbb{C}$ in \cite{ZhongBY2024Advs} (see also \cite{ZhongBercovici2025}). 

Since the Brown measure $\mu_{x+c}$ satisfies many regularity properties, it is natural to ask whether the support of $\mu_{x+c}$
coincides
with the spectrum of $x+c$.
Bordenave and Capitaine showed in~\cite{BordenaveCapitaine2016cpam} that this is indeed the case under some technical assumptions (see \cite[Condition (A3) and Proposition 1.2]{BordenaveCapitaine2016cpam}).

In this paper, we study a certain class of s.o.t.-quasinilpotent operators $z$, which have spectra that are disks of radius $1$ and, thus,
have Brown measures whose supports
are proper subsets of their spectra.
These are slightly more general versions of the operator found in 4.10 of~\cite{Br86}.
We then consider free circular perturbations of them, namely, the opertors $z+\sqrt{t}c$,
where $c$ is a circular operator, $*$-free from $z$ and satisfying $\tau(c^*c)=1$, and where $t>0$.
We describe the support of the Brown measure of these $z+\sqrt{t}c$ and prove results about their spectra.
While these must agree when $t$ is large enough (see Corollary~\ref{cor:larget}), 
they are not always equal to each other.
This breaks the pattern found in~\cite{BordenaveCapitaine2016cpam, Zhong}.
Moreover, we observe that if the spectrum of $z$ equals the support of $\mu_{z+\sqrt{t_0}c}$ for some $t_0>0$, then the spectrum of $z+\sqrt{t}c$ equals to the support of $\mu_{z+\sqrt{t}c}$ for all $t>t_0$. 

As we were preparing a final version of our manuscript, Hall and Ho independently obtained a result characterizing the equality condition in our Theorem \ref{thm:main} using a different approach. See \cite[Theorem 3.3 and Theorem 3.4]{HallHo2025spectrum}. They also studied similar results for free multiplicative Brownian motions. 

The the rest of this paper is organized as follows. In Section \ref{sec:preliminaries}, we provide some background and preliminary results. We calculated the support of Brown measure in Section \ref{sec:support-Brown} and the spectrum in Section \ref{sec:spectra}. In Section \ref{sec:examples}, we provide some explicit examples. 

\section{Preliminaries and background}
\label{sec:preliminaries}
Let $T\in\mathcal{M}$. Denote by $|T|=\sqrt{T^*T}$ by functional calculus. It is known that the function $\lambda\mapsto \tau(\log(|\lambda-T|))$ is a subharmonic function on $\mathbb{C}$. The Brown measure, denoted by $\mu_T$, of $T$ is a probability measure on $\mathbb{C}$ characterized by its logarithmic potential as follows
\[
  \int_\mathbb{C}\log|\lambda-u|d\mu_T(u)=\tau(\log(|\lambda-T|)), \qquad \lambda\in\mathbb{C}. 
\]

The following result concerning the Brown measure of $x+\sqrt{t}c$ was proved in \cite{Bordenave-Caputo-Chafai-cpam2014, HoZhong2023JEMS} for $x$ being normal or self-adjoint. The Brown measure formula for the general case was established in \cite{Zhong}. The absolute continuity result was proved in \cite{ZhongBY2024Advs}. 

\begin{thm}{\cite{Zhong, ZhongBY2024Advs, Bordenave-Caputo-Chafai-cpam2014}}
\label{thm:Brown-addition-c}
Suppose $x,c\in\Mcal$ are $*$-free and $c$ is a circular element with $\tau(c^*c)=1$.
For $t>0$, let $c_t=\sqrt t\,c$.
Then the Brown measure $\mu_{x+c_t}$ of $z+c_t$ has support equal to
\begin{equation}\label{eq:musupp}
\overline{\left\{\lambda\in\Cpx\,\Big|\,\tau(|x-\lambda|^{-2})>\frac1t\right\}}.
\end{equation}
Moreover $\mu_{x+c_t}$ is absolutely continuous with respect to Lebesgue measure.

For $\lambda\in\mathbb{C}$ such that $\tau(|x-\lambda|^{-2})>\frac1t$, denote by $\delta(\lambda)>0$
the unique positve value such that
\[
\tau((|x-\lambda|^2+\delta(\lambda)^2)^{-1})=\frac1t.
\]
The corresponding density
at the point $\lambda$ is given by 
\[
  \frac{1}{\pi}\left(\delta(\lambda)^2\tau(h^{-1}k^{-1})+\frac{\vert \tau((\lambda-x)h^{-2}) \vert^2}{\tau(h^{-2})} \right),
\]
where 
\[
 h=(\lambda-x)^*(\lambda-x)+\delta(\lambda)^2, \quad k=(\lambda-x)(\lambda-x)^*+\delta(\lambda)^2.
\]
\end{thm}
Of course, in~\eqref{eq:musupp},
\[
\tau(|x-\lambda|^{-2})=\int_{[0,\infty)}t^{-2}\,d\mu_{|x-\lambda|}(t)\in(0,\infty],
\]
where $\mu_{|x-\lambda|}$ is the distribution with respect to $\tau$ of the positive operator $|x-\lambda|$.
If $x-\lambda$ has a nonzero kernel, then $\tau(|x-\lambda|^{-2})=\infty$.
If $x-\lambda$ has zero kernel, then we may regard $|x-\lambda|^{-2}$ as a positive, unbounded operator affiliated
with $\Mcal$, and $\tau(|x-\lambda|^{-2})$ has the usual interpretation as the trace of this operator.

We now construct a class of s.o.t.-quasinilpotent operators, on the theme of~4.10 of~\cite{Br86}.
We may arrange that $\Mcal$ contains a unital copy of a direct sum
\[
\bigoplus_{k=1}^\infty M_{n_k}(\Cpx),
\]
and that the restriction of $\tau$ to this subalgebra is
\[
\bigoplus_{k=1}^\infty \alpha_{n_k}\tr_{n_k},
\]
where $1\le n_1<n_2<\cdots$, where $\tr_{n_k}$ is the normalized trace on $M_{n_k}(\Cpx)$ and where the weights $\alpha_{n_k}$ are
strictly positive and satisfy $\sum_{k=1}\alpha_{n_k}=1$.
Actually, to ease notation, we will simply specify $\alpha_1,\alpha_2,\ldots\in[0,1)$  satisfying $\sum_{n=1}^\infty\alpha_n=1$ with
$\alpha_n>0$ for infinitely many values of $n$
and let $n_1,n_2,\ldots$ be those values of $n$ for which $\alpha_n>0$.

Consider the element
\begin{equation}\label{eq:z}
z=\oplus_{k=1}^\infty J_{n_k},
\end{equation}
of this subalgebra, where
\[
J_n=\sum_{i=1}^{n-1}e_{i,i+1}^{(n)}=\left(\begin{matrix}0&1\\&0&\ddots\\&&\ddots&1\\&&&0\end{matrix}\right)\in M_n(\Cpx)
\]
is the $n\times n$ Jordan block.
It is easy to check that $z$ is s.o.t.-quasinilpotent, so that its Brown measure is concentrated at $0$,
but that it is not quasinilpotent.
The spectrum of $z$ is known to be the closed unit disk.
(See, for example, the discussion following equation~(1) of~\cite{DNZ} for an explication.)

We study the free circular perturbation $z+c_t$ of $z$ as described in Theorem~\ref{thm:Brown-addition-c}.
We intend to show that sometimes the support of the Brown measure of $z+c_t$ is strictly smaller than the spectrum of $z+c_t$.

In fact, to further ease (and abuse) notation, we identify elements of the von Neumann algebra
\[
\bigoplus_{n=1}M_n(\Cpx)
\]
with elements of $\Mcal$, via the possibly noninjective, unital $*$-homomorphism into $\Mcal$ whose composition
with the trace $\tau$ on $\Mcal$ is the trace
\[
\bigoplus_{n=1}^\infty \alpha_n\tr_n.
\]
In this way, $z$ is identified with
\[
\oplus_{n=1}^\infty J_n.
\]

\section{On the supports of Brown measure}
\label{sec:support-Brown}
In this section, we compute the support of the Brown measure of $z+\sqrt{t}c$ using Theorem \ref{thm:Brown-addition-c}. 

\begin{lemma}\label{lem:tauest}
For the particular operator $z$ as~\eqref{eq:z} and $\lambda\in\Cpx$, we have
\[
\tau(|z-\lambda|^{-2})=\begin{cases}
\sum_{p=0}^\infty|\lambda|^{-2(p+1)}\sum_{n=p+1}^\infty\alpha_n(1-\frac pn),&\text{if }\lambda\ne0 \\
\infty,&\text{if }\lambda=0.
\end{cases}
\]
\end{lemma}
\begin{proof}
If $\lambda=0$ then $z-\lambda$ has a nonzero kernel and $\tau(|z-\lambda|^{-2})=\infty$.
Assume $\lambda\ne0$.
Then $(\lambda-z)^{-1}$ is the possibly unbounded operator
\[
\bigoplus_{n\ge1}\, (\lambda I_n-J_n)^{-1}
\]
affiliated to $\Mcal$.
For each $n\ge1$, we have
\[
(\lambda I_n-J_n)^{-1}=\sum_{p=0}^{n-1}\lambda^{-p-1}J_n^p,
\]
where $J_n^0$ means the identity matrix $I_n$.
Thus,
\begin{align*}
\tr_n\left(|\lambda I_n-J_n|^{-2}\right)&=\sum_{0\le p,q\le n-1}(\lambdabar)^{-p-1}\lambda^{-q-1}\tr_n((J_n^*)^pJ_n^q)
\\ &=\sum_{p=0}^{n-1}|\lambda|^{-2(p+1)}\left(\tfrac{n-p}n\right),
\end{align*}
and
\[
\tau(|z-\lambda|^{-2})=\sum_{n=1}^\infty\alpha_n\sum_{p=0}^{n-1}|\lambda|^{-2(p+1)}(1-\tfrac pn).
\]
Now reordering the sums yields the desired formula.
\end{proof}

For $q\ge1$, let $\beta_q=\sum_{n=q}^\infty\alpha_n(1-\frac{q-1}n)$ and note that we have
\[
1=\beta_1>\beta_2>\cdots>0,\qquad\lim_{q\to\infty}\beta_q=0.
\]
Let $g:[0,\infty]\to[0,\infty]$ be the function
\begin{equation}\label{eq:gseries}
g(x)=\sum_{q=1}^\infty \beta_qx^q=x+\sum_{q=2}^\infty \beta_qx^q,
\end{equation}
with the conventions $g(\infty)=\infty$ and $g(x)=\infty$ if the series above diverges.
Recalling that $\sum_{n=1}^\infty\alpha_n=1$, from Lemma~\ref{lem:tauest} we have
\begin{equation}\label{eq:taug}
\tau(|z-\lambda|^{-2})=\begin{cases}
g(|\lambda|^{-2}),&\text{if }\lambda\ne0 \\
\infty,&\text{if }\lambda=0.
\end{cases}
\end{equation}
Let $b_*$ be the radius of convergence of the power series on the right hand side of~\eqref{eq:gseries}.
Since $\beta_q<1$ for all $q$, we have $b_*\ge1$.
The restriction $g\restrict_{[0,b_*)}$ of $g$ to $[0,b_*)$ is a strictly increasing, real analytic function onto the interval $[0,g(b_*))$,
where $g(b_*)\in[0,\infty]$.
We let $\ginv:[0,g(b_*))\to[0,b_*)$ denote the inverse with respect to composition of $g\restrict_{[0,b_*)}$.
Note that $\ginv$ is strictly increasing and real analytic on $[0,g(b_*))$.

\begin{prop}\label{prop:BrownMeasGamma}
Let $t>0$.
Then the support of the Brown measure $\mu_{z+c_t}$ of the circular perturbation $z+c_t$ is equal to the closed disk $\gamma(t)\Dbbbar$, where $\Dbbbar$ is the closed unit disk centered at the origin and
\begin{equation}
  \label{defn:gamma-t}
  \gamma(t)=\begin{cases}
\frac1{\sqrt{b_*}},&\text{if } t\le\frac1{g(b_*)}, \\
\frac1{\sqrt{\ginv(1/t)}},&\text{if } t>\frac1{g(b_*)}.
\end{cases}
\end{equation}
Moreover, $\gamma$ is a nondecreasing, continuous function.
It is strictly increasing on the interval $\left(\frac1{g(b_*)},\infty\right)$ and its asymptotic behavior as $t\to\infty$ is
\begin{equation}\label{eq:gammaasympt}
\gamma(t)=\sqrt t+\frac{\beta_2}{2\sqrt t}+O\left(\frac1{t^{3/2}}\right).
\end{equation}
\end{prop}
\begin{proof}
By Theorem~\ref{thm:Brown-addition-c} and equation~\eqref{eq:taug},
$\supp(\mu_{z+c_t})$
is the closure of the set
\[%\begin{equation}\label{eq:lamset}
\Lambda_0=\{0\}\cup\left\{\lambda\in\Cpx : g(|\lambda|^{-2})>\frac1t\right\}.
\]%\end{equation}
If $|\lambda|<1/\sqrt{b_*}$, then $g(|\lambda|^{-2})=\infty$.
So $\frac1{\sqrt{b_*}}\Dbb$ is always contained in $\Lambda_0$. %the set~\eqref{eq:lamset}.
If $|\lambda|=1/\sqrt{b_*}$, then $g(|\lambda|^{-2})=g(b_*)$ and $\lambda\in\Lambda_0$ if and only if $t>\frac1{g(b_*)}$.
If $|\lambda|>1/\sqrt{b_*}$, then, since $\ginv$ is strictly increasing on the interval $[0,g(b_*))$, 
\[
\lambda\in\Lambda_0\quad\Longleftrightarrow\quad|\lambda|^{-2}>\ginv(1/t)
\quad\Longleftrightarrow\quad|\lambda|<\frac1{\sqrt{\ginv(1/t)}}.
\]
Thus, we have
\[
\Lambda_0=\begin{cases}
\frac1{\sqrt{b_*}}\Dbb,&\text{if } t\le\frac1{g(b_*)}, \\
\frac1{\sqrt{\ginv(1/t)}}\Dbb,&\text{if } t>\frac1{g(b_*)}.
\end{cases}
\]
Taking the closure yields the result about $\supp(\mu_{z+c_t})$.

Since $\ginv$ is strictly increasing and continuous on the interval $[0,g(r^*))$, it follows that $\gamma$ is strictly increasing
and continuous on the interval $\left(\frac1{g(b_*)},\infty\right)$. In order to show that $\gamma$ is continuous on $(0,\infty)$
it remains to show, when $g(b_*)<\infty$, that
\begin{equation}\label{eq:gamconts}
\lim_{t->(1/g(b_*))^+}\gamma(t)=\frac1{\sqrt{b_*}}
\end{equation}
holds.
However, as $t$ approaches $1/g(b_*)$ from above, $1/t$ approaches $g(r^*)$ from below.
Since $\ginv$ is increasing and maps $[0,g(b_*))$ onto $[0,r^*)$, the value $\ginv(1/t)$ tends to the limit $b_*$
as $t$ decreases to $1/g(r^*)$, and~\eqref{eq:gamconts} holds.

Concerning the asymptotic behavior of $\gamma$ as $t\to\infty$, since $g$ extends to a function holomorphic in a neighborhood of $0$ with the given power series expansion around $0$,
the function $\ginv$ is the restriction to $[0,g(b_*))$ of a function that is holomorphic in a neighborhood of $0$.
We can find the power series expansion of this function around $0$ and it shows that the asymptotic behavior of $\ginv$ near $0$ is
\[
\ginv(y)=y-\beta_2y^2+O(y^3).
\]
Hence, we get the following asymptotic expansions as $t\to\infty$:
\begin{align*}
\ginv(1/t)&=\tfrac1t-\beta_2\tfrac1{t^2}+O(\tfrac1{t^3})=\tfrac1t\left(1-\beta_2\tfrac1t+O(\tfrac1{t^2})\right), \\
\sqrt{\ginv(1/t)}&=\tfrac1{\sqrt t}\sqrt{1-\tfrac{\beta_2}t+O(\tfrac1{t^2})}=\tfrac1{\sqrt t}\left(1-\tfrac{\beta_2}{2t}+O(\tfrac1{t^2})\right), \\
\tfrac1{\sqrt{\ginv(1/t)}}&=\sqrt t\left(1-\tfrac{\beta_2}{2t}+O(\tfrac1{t^2})\right)^{-1}=\sqrt t\left(1+\tfrac{\beta_2}{2t}+O(\tfrac1{t^2})\right).
\end{align*}
This proves the asymptotic expansion~\eqref{eq:gammaasympt}.
\end{proof}

\section{On the spectra}
\label{sec:spectra}

In this section we investigate the spectra of the free circular perturbations $z+c_t$ of the operators $z$ described
in Section~\ref{sec:preliminaries}.

%\begin{rem}\label{rem:spectrumDisk}
By Remark~4.4 of~\cite{Br86}, we know that, for a general element of a tracial von Neumann algebra,
every connected component of the spectrum must meet the support of the Brown measure.
In addition, we easily see that multiplying $z$ by a complex number of modulus $1$ does not change
its $*$-distribution, and the same applies to each $z+c_t$.
Thus, the spectrum of $z+c_t$ is invariant under all rotations.
Since, by Proposition~\ref{prop:BrownMeasGamma}, the Brown measure of $z+c_t$ is supported on a disk centered at the origin,
we see that the spectrum of $z+c_t$ must be a closed disk centered at the origin.
We let $r_t$ denote the radius of this disk.
We summarize these observations in the following proposition.
\begin{prop}\label{prop:spectrumDisk}
The spectrum of the circular purturbation $z+c_t$ is the closed disk $r_t\Dbbbar$ for some $r_t\ge0$.
\end{prop}

\begin{lemma}\label{lem:zcnonneg}
Consider a word $w$ in $z$, $z^*$, $c_t$ and $c_t^*$.
Then $\tau(w)\ge0$.
\end{lemma}
\begin{proof}
Using the $*$-freeness of $z$ and $c_t$,
we may apply the noncrossing moment-cumulant formula to write $\tau(w)$ in terms of cumulants of the pair $(c_t,c_t^*)$ and
mixed moments of the pair $(z,z^*)$.
The latter are quantities of the form $\tau(z^{\eps(1)}z^{\eps(2)}\cdots z^{\eps(p)})$, where $\eps(1),\ldots,\eps(p)\in\{*,1\}$.
Since, for each $n\ge1$, all entries of the matrix $J_n^{\eps(1)}J_n^{\eps(2)}\cdots J_n^{\eps(p)}$ are nonnegative integers,
we always have
\[
\tau(z^{\eps(1)}z^{\eps(2)}\cdots z^{\eps(p)})\ge0.
\]
Since all noncrossing cumulants of the pair $(c_t,c_t^*)$ are zero, except for the two values
$\kappa(c_t,c_t^*)=t$ and $\kappa(c_t^*,c_t)=t$, the moment-cumulant formula expresses $\tau(w)$ as a sum of terms,
each of the form an integer power of $t$ times a product of mixed moments of the pair $(z,z^*)$.
It is now clear that each such sum is nonnegarive.
\end{proof}

Recall that the spectrum of Voiculescu's circular operator $c$ is the closed unit disk centered at the origin, which we denote $\Dbbbar$, and, thus, the spectrum of $c_t$ is $\sqrt t\, \Dbbbar$.

\begin{prop}\label{prop:specrad}
For every $t>0$, we have $r_t\ge\max(1,\sqrt t)$.
\end{prop}
\begin{proof}
Let $r_t$ denote the spectral radius of $z+c_t$ and let $r_0$ denote the spectral radius of $z$.
Clearly, $\|z^n\|=1$ for all $n\ge1$, so the spectral radius formula yields
\[
r_0=\lim_{n\to\infty}\|z^n\|^{1/n}=1.
\]
We have, moreover,
\[
\|(z+c_t)^n\|=\lim_{k\to\infty}\tau\left(\big((z^*+c_t^*)^n(z+c_t)^n\big)^k\right)^{\frac{1}{2nk}}
\]
and similarly for $\|z^n\|$ and $\|c_t^n\|$.
Thus, using the spectral radius formula for each of the operators, it will suffice to show that, for all $n,k\in\Nats$, the inequality
\begin{equation}\label{eq:tauineq}
\tau\left(\big((z^*+c_t^*)^n(z+c_t)^n\big)^k\right)\ge\tau\left(\big((z^*)^nz^n\big)^k\right)+\tau\left(\big((c_t^*)^nc_t^n\big)^k\right)
\end{equation}
holds.
But expanding the powers found in the left hand side of~\eqref{eq:tauineq} and distributing we get the sum of the right hand side of~\eqref{eq:tauineq}
and a further $2^{2nk}-2$ terms, each of which is equal to $\tau$ applied to a word of length $2nk$ in letters
$z^*$, $c_t^*$, $z$ and $c_t$.
It will suffice to know that each of these terms is nonnegative.
This was proved in Lemma~\ref{lem:zcnonneg}.
\end{proof}

We now review Biane's work \cite{Biane1997} on free convolution with a semicircular element. Let $\mu$ be a probability measure on $\mathbb{R}$ and denote by $\sigma_{t}$ the semicircular distribution with mean zero and variance $t$. Let 
\[
  U_t=\left\{ a\in\mathbb{R}: \int_\mathbb{R}\frac{d\mu(s)}{(a-s)^2} >\frac{1}{t}\right\}.
\]
Define the function $\nu_t:\mathbb{R}\rightarrow\mathbb{R}_+$ as 
\[
  \nu_t(a)=\inf\left\{ \nu\geq 0: \int_\mathbb{R}\frac{d\mu(s)}{(a-s)^2+\nu^2} \leq \frac{1}{t} \right\}.
\]
Then $U_t$ is an open set of $\mathbb{R}$ and the function $\nu_t$ is continuous on $\mathbb{R}$, analytic on $U_t$. Let 
\[
  \psi_t(a)=a+t\int_\mathbb{R}\frac{(a-s)d\mu(s)}{(a-s)^2+v_t(a)^2}.
\]
\begin{thm}\cite[Corollary 3 and Proposition 3]{Biane1997}
 \label{thm:4.4.support}
The map $\psi_t:\mathbb{R}\rightarrow\mathbb{R}$ is a homeomorphism. The support of the measure $\mu\boxplus \sigma_t$ has no isolated point and the interior of the support of $\mu\boxplus \sigma_t$ is the image of $U_t$ by the homeomorphism $\psi_t$. 

Moreover, the support $\text{supp}(\mu)$ is contained in $\overline{U_t}$, the closure of $U_t$.
\end{thm}

The following is a consequence of Biane's results (see also \cite[Proposition 2.2 and Theorem 1.4 (A)]{Cap2014}).
\begin{lemma}
  \label{lemma:Cap2014}
For any $x$ freely independent from $c_t$ and $\lambda\in\mathbb{C}$, we have
 \begin{align*}
   0\notin \text{supp}(\mu_{|x+c_t-\lambda|}) \Longleftrightarrow 
    0\notin  \text{supp}(\mu_{|x-\lambda|}) \,\, \text{and}\,\, \int_\mathbb{R}\frac{1}{s^2}d\mu_{|x-\lambda|}(s)<\frac{1}{t}.
 \end{align*}
Equivalently, we have 
\begin{align}
  \label{eqn:spec-equiv}
   \lambda\in \text{spec}(x+c_t) \Longleftrightarrow 
    \lambda\in \text{spec}(x) \,\, \text{or}\,\, \tau(|x-\lambda|^{-2})\geq\frac{1}{t}.
 \end{align}
\end{lemma}
\begin{proof}
Let $u$ be a Haar unitary operator freely independent from $\{x,c_t\}$, then $|x+c_t-\lambda|$ has the same distribution as $|u(x-\lambda)+c_t|$. Notice that $u(x-\lambda)$ is an $R$-diagonal operator freely independent from $c_t$. By \cite[Proposition 3.5]{HL2000} (see also \cite{NS1995}) we have 
\[
  \widetilde{\mu}_{|x+c_t-\lambda|}=\widetilde{\mu}_{|x-\lambda|}\boxplus\sigma_t,
\]
where $\widetilde{\mu}$ denotes the symmetrization of $\mu$. Therefore, $0\notin \text{supp}(\mu_{|x+c_t-\lambda|})$ if and only if $0\notin \text{supp}(\widetilde{\mu}_{|x-\lambda|}\boxplus\sigma_t)$. 

We now apply Theorem \ref{thm:4.4.support} to the case $\mu=\widetilde{\mu}_{|x-\lambda|}$. Note that in this case $\nu_t(-a)=\nu_t(a)$ and $\psi_t(-a)=-\psi_t(a)$ for any $a\in\mathbb{R}$. In particular, $\psi_t(0)=0$. Suppose that 
$0\notin \text{supp}(\widetilde{\mu}_{|x-\lambda|}\boxplus\sigma_t)$. It then implies that $0\notin \overline{U_t}$. Hence, $\int_\mathbb{R}\frac{1}{s^2}d\widetilde{\mu}_{|x-\lambda|}(s)\leq\frac{1}{t}$. Note that the identity does not hold because the function 
\[
   a\mapsto \int_\mathbb{R}\frac{d\mu(s)}{(a-s)^2}
\]
is strictly convex on any interval $(\alpha,\beta)\subset (\mathbb{R}\backslash \text{supp}(\mu))$.
By Theorem \ref{thm:4.4.support}, we have $0\notin \text{supp}(\widetilde{\mu}_{|x-\lambda|})$. This shows that
\begin{align*}
   0\notin \text{supp}(\mu_{|x+c_t-\lambda|}) \Longrightarrow 
    0\notin  \text{supp}(\mu_{|x-\lambda|}) \,\, \text{and}\,\, \int_\mathbb{R}\frac{1}{s^2}d\mu_{|x-\lambda|}(s)<\frac{1}{t}.
 \end{align*}
 The converse is also true by applying Theorem \ref{thm:4.4.support}.
\end{proof}

Recall from Proposition~\ref{prop:BrownMeasGamma} that the support of Brown measure of $z+c_t$ equals $\gamma(t)\Dbbbar$, where $\gamma(t)$.
Of course, we must have $\gamma(t)\le r_t$ for all $t>0$.
\begin{thm}\label{thm:main}
Let $t>0$ and suppose $\gamma(t)>1$.
Then $\gamma(t)=r_t$.
\end{thm}
\begin{proof}
Recall that $b_*$ is the radius of convergence of the power series defining $g(|\lambda|^{-2})$ and $b_*\ge1$.
Since $\gamma(t)>\frac1{\sqrt{b_*}}$, using \eqref{defn:gamma-t}, we must have $t>\frac1{g(b_*)}$ and $\gamma(t)=\frac1{\sqrt{\ginv(1/t)}}$.

Since $\gamma(t)\le r_t$, we must only show that if $\lambda\in\text{spec}(z+c_t)$, then $|\lambda|\le\gamma(t)$.
Taking $\lambda\in\text{spec}(z+c_t)$, by the equivalence~\eqref{eqn:spec-equiv}, either $\lambda\in\text{spec}(z)$ or $\tau(|z-\lambda|^{-2})\ge\frac1t$.
However, recalling $\text{spec}(z)=\Dbbbar$, in the first case we have $|\lambda|\le1<\gamma(t)$, while the second case means precisely
$g(|\lambda|^{-2})\ge\frac1t$, by the definition of $g$.
Since $\ginv$ is monotone increasing, this implies
$|\lambda|^{-2}\ge\ginv(1/t)$, which implies
\[
|\lambda|\le \frac1{\sqrt{\ginv(1/t)}}=\gamma(t).
\]
This establishes the result. 
\end{proof}

\begin{cor}\label{cor:larget}
For every instance of $z$, there exists $u>0$ such that $\gamma(t)=r_t$ for all $t\ge u$.
\end{cor}
\begin{proof}
Since $\lim_{u\to0}g^{\langle-1\rangle}(u)=0$, from the formula in Proposition~\ref{prop:BrownMeasGamma} we deduce $\lim_{t\to\infty}\gamma(t)=\infty$.
Thus, $\gamma(t)$ is eventually greater than $1$ and Theorem~\ref{thm:main} applies.
\end{proof}

\section{Some particular cases}
\label{sec:examples}

In this section, for some concrete choices of $\alpha_n$, we employ the results of the previous two sections to exhibit different behaviors of the support of Brown measure versus the spectrum of $z+c_t$.
Recall that the support of Brown measure of $z+c_t$ is $\gamma(t)\overline{\mathbb{D}}$ and the spectrum of $z+c_t$ is $r_t\overline{\mathbb{D}}$.

\begin{example}\label{ex:r2}
In this example, $\gamma(t)$ is strictly increasing on $(0,\infty)$, is bounded away from zero and is strictly less than $r_t$ on some interval $(0,\eps)$.
Take $\alpha_n=2^{-n}$ for all $n$.
Then for all $q\ge1$,
\[
\tfrac{2^{-q}}q=2^{-q}\left(1-\tfrac{q-1}q\right)<\beta_q=\sum_{n=q}^\infty 2^{-n}\left(1-\tfrac{q-1}n\right)\le\sum_{n=q}^\infty2^{-n}=2^{-q+1}.
\]
From this we easily compute $b_*=2$ and we have
\[
g(b_*)\ge\sum_{q=1}^\infty\frac1q=\infty.
\]
Thus, $\gamma$ is strictly increasing on the interval $(0,\infty)$ and
\[
\lim_{t\to0^+}\gamma(t)=\frac1{\sqrt{b_*}}=\frac1{\sqrt2}.
\]
Since, $\gamma$ is continuous and $r_t\ge1$ for all $t$, we have $\gamma(t)<r_t$ on some interval $(0,\eps)$.
This answers negatively a question of the third author~\cite{Zhong}.
\end{example}

\begin{example}\label{ex:gr}
In this example, $\gamma(t)=1$ for all $t$ in a nondegenerate interval starting at $0$, but we don't know the whether $\gamma(t)=r_t$ for any of these values.
Take $\alpha_n=\kappa n^{-3}$ for all $n$, where $\kappa=(\sum_{n=1}^\infty n^{-3})^{-1}=\zeta(3)^{-1}$.
Then, for all $q\ge1$,
\[
\frac\kappa{q^4}=\alpha_q\left(1-\tfrac{q-1}q\right)<\beta_q\le\sum_{n=q}^\infty\alpha_n=\kappa\sum_{n=q}^\infty\frac1{n^3}
<\kappa \left(\frac1{q^3}+\int_{q}^\infty\frac1{t^3}\,dt\right)\le\frac{3\kappa}{q^2}.
\]
From these bounds, we get $b_*=1$ and
\[
g(b_*)\le3\kappa\sum_{q=1}^\infty \frac1{q^2}<\infty.
\]
Thus, $\gamma(t)=1$ for all $t$ in the nondegenerate interval $(0,\tfrac1{g(b_*)}]$.
In fact, we have
\[
g(b_*)>\beta_1=1
\]
and $\frac1{g(b_*)}<1$.
Using our crude lower bound for $r_t$ found in Proposition~\ref{prop:specrad},
we cannot decide whether $\gamma(t)<r_t$ holds for any values of $t$ in the interval $(0,\frac1{g(b_*)}]$.
\end{example}

\begin{example}\label{ex:r2gr}
In this example, $\gamma(t)=\frac1{\sqrt{2}}<r_t$ for all $t$ in some nondegenerate interval $(0,\eps)$.
Take $\alpha_n=\frac{\kappa}{2^{n}n^{2}}$ for all $n$, where $\kappa$ is the appropriate constant.
Then, for all $q\ge1$,
\[
\frac{\kappa}{2^{q}q^3}=\alpha_q\left(1-\tfrac{q-1}{q}\right)<\beta_q\le\sum_{n=q}^\infty\alpha_n=\kappa\sum_{n=q}^\infty\frac{1}{2^{n}n^2}
<\frac\kappa{q^2}\sum_{n=q}^\infty \frac{1}{2^n}=\frac{\kappa}{2^{q-1}q^2}.
\]
From these bounds, we get $b_*=2$ and also
\[
g(b_*)<2\kappa\sum_{q=1}^\infty \frac1{q^2}<\infty.
\]
Thus, $\gamma(t)=\frac1{\sqrt{2}}$ for all $t$ in the nondegenerate interval $(0,\frac1{g(b_*)}]$,
and for all $t$ in this interval, $\gamma(t)<r_t$.
\end{example}

\section{Perturbation by $R$-diagonal operators}

We now extend some of the previous results to the case where we perturb by an $R$-diagonal instead of circular operator.

Let $T\in\mathcal{A}$ be an $R$ diagonal operator and $x$ be an operator that is $*$-free from $T$. We recall some Brown measure result obtained in \cite{ZhongBercovici2025}. We assume that $U\in\mathcal{A}$ is a Haar unitary operator that is $*$-free from $\{x, T\}$. For $\lambda\in\mathbb{C}$, the selfadjoint operator $|x+T-\lambda|$ has the same distribution as $T^{(\lambda)}=|U(x-\lambda)+T|$. Since $U(x-\lambda)$ is also $R$-diagonal, we then have 
\[
   \widetilde{\mu}_{T^{(\lambda)}}=\mu_1^{(\lambda)}\boxplus \mu_2,
\]
where 
\[
  \mu_1^{(\lambda)}= \widetilde{\mu}_{|x-\lambda|}\qquad\text{and}\qquad \mu_2=\widetilde{\mu}_{|T|}.
\]
Denote by $\omega_1^{(\lambda)}$ and  $\omega_2^{(\lambda)}$ the subordination functions associated with this free convolution. 
It is known that both $\omega_1^{(\lambda)}$ and  $\omega_2^{(\lambda)}$ can be extended as continuous functions on $\mathbb{C}^+\cup \mathbb{R}$ taking values on $\mathbb{C}^+\cup \mathbb{R}\cup\{\infty\}$. In particular, we note that for $i=1, 2$ we have 
\[
   \omega_i^{(\lambda)}(0)=\lim_{\varepsilon\rightarrow 0^+}\omega_i^{(\lambda)}(i\varepsilon)\in i\mathbb{R}^+\cup \{0,\infty\}.
\]

We define subsets of $\mathbb{C}$ as follows:
\begin{align}
\label{eqn:defn-Omega}
 \begin{cases}
   S=\{\lambda: \omega_1^{(\lambda)}(0)=\omega_2^{(\lambda)}(0)=0\};\\
   F_1=\left\{\lambda: \tau(|T|^2)\cdot \tau(|x-\lambda|^{-2})\leq 1 \right\};\\
   F_2=\left\{\lambda: \tau(|T|^{-2})\cdot \tau(|x-\lambda|^{2})\leq 1 \right\};\\
   F=F_1\cap F_2, \qquad\text{and}\\
   \Omega=\mathbb{C}\backslash(S\cup F_1\cup F_2).
 \end{cases}
\end{align}

\begin{thm}{\cite[Section 3]{ZhongBercovici2025}}
\label{thm:Brown-x+T}
We have $S=\{\lambda: \tau(ker(x-\lambda))+\tau(ker(T))\geq 1\}$ which is a finite set, disjoint from $F_1\cup F_2$. The set $F_1$ is a closed set. The set $F_2$ is $\emptyset$, $\{\tau(x)\}$, or a closed disk centered at $\tau(x)$. The set $F$ consists of at most two points and $F$ is contained in the boundary of $\Omega$. The set $\Omega$ and $\Omega\cup S$ are open. 

The Brown measure $\mu_{x+T}$ is absolutely continuous relative to the area measure on $\Omega$ and it has a positive, real-analytic density in that open set. The support of the Brown measure $\mu_{x+T}$ is the closure of $\Omega$. 
\end{thm}

We now aim to obtain a result analogue to Lemma 4.5 for $R$-diagonal operators. 

\begin{lemma}\label{lemma:3.5}
	Suppose $T_1, T_2$ are freely independent $R$-diagonal operators in $\mathcal{A}$. Suppose that $T_1$ is invertible and 
	$\tau(|T_1|^{-2})\cdot\tau(|T_2|^2)<1$, then $T_1+T_2$ is invertible $R$-diagonal element and, moreover 
	\[
	  \frac{1}{\tau(|T_1+T_2|^{-2})}=\frac{1}{\tau(|T_1|^{-2})}-\tau(|T_2|^2).
	\]
\end{lemma}
\begin{proof}
Recall that for any $R$-diagonal element $T$, we have $\Vert T\Vert=\tau(|T|^2)$ (see \cite{HL2000}).

Since $T_1^{-1}T_2$ is also $R$-diagonal, by
\cite{HL2000} its spectral radius is
\begin{align*}
\norm{T_1^{-1}T_2}_2&=\tau\!\left(T_2^*(T_1^{-1})^*T_1^{-1}T_2\right)^{1/2}\\
&=\tau(T_2^*T_2)^{1/2}\,
\tau\left((T_1^{-1})^*T_1^{-1}\right)^{1/2}\\
&=\norm{T_2}_2\,\norm{T_1^{-1}}_2\\
& <1.
\end{align*}
Thus, the Neumann series converges in operator norm, and
\begin{align*}
 (T_1+T_2)^{-1}
 &=\left(T_1(I+T_1^{-1}T_2)\right)^{-1}=\left(\sum_{k=0}^{\infty}(-1)^k(T_1^{-1}T_2)^k\right)T_1^{-1}.
\end{align*}
Therefore,
\begin{align*}
 \left|(T_1+T_2)^{-1}\right|^2
 &=(T_1^{-1})^*
 \left[
 \sum_{k_1,k_2\geq0}(-1)^{k_1+k_2}
 \left(T_2^*(T_1^{-1})^*\right)^{k_1}
 (T_1^{-1}T_2)^{k_2}
 \right]T_1^{-1}.
\end{align*}
By traciality,
\begin{align*}
 \tau\!\left(|T_1+T_2|^{-2}\right)&=\tau\!\left(\left|(T_1+T_2)^{-1}\right|^2\right)\\
 & =\sum_{k_1,k_2\geq0}(-1)^{k_1+k_2}
 \tau\!\left(
 (T_1^{-1})^*
 \left(T_2^*(T_1^{-1})^*\right)^{k_1}
 (T_1^{-1}T_2)^{k_2}T_1^{-1}
 \right).
\end{align*}
Since $T_1$ and $T_2$ are $*$-free and $R$-diagonal, the terms in the sum vanish for $k_1\neq k_2$, while for $k_1=k_2=k$ we get
$$\tau\!\left(
 (T_1^{-1})^*
 \left(T_2^*(T_1^{-1})^*\right)^{k}
 (T_1^{-1}T_2)^{k}T_1^{-1}
 \right)=
 \tau\!\left(|T_1^{-1}|^2\right)^{k+1}
 \tau\!\left(|T_2|^2\right)^{k}.$$
It follows that
\begin{align*}
 \tau\!\left(|T_1+T_2|^{-2}\right)
 &=\tau\!\left(|T_1^{-1}|^2\right)
 \sum_{k=0}^{\infty}
 \left[
 \tau\!\left(|T_1^{-1}|^2\right)
 \tau\!\left(|T_2|^2\right)
 \right]^k\\
 &=\frac{\tau\!\left(|T_1^{-1}|^2\right)}
 {1-\tau\!\left(|T_1^{-1}|^2\right)\tau\!\left(|T_2|^2\right)}.
\end{align*}
The desired claim follows from taking inverses.
\end{proof}

\begin{prop}\label{prop:direction-1}
	If $\lambda\notin \text{spec}(x)$ and $\tau(|T|^2)\cdot \tau(|x-\lambda|^{-2})< 1$, then $\lambda\notin \text{spec}(x+T)$. Moreover, we have 
	\[
	\frac{1}{\tau(|x+T-\lambda|^{-2})}=\frac{1}{\tau(|x-\lambda|^{-2})}-\tau(|T|^2).
	\]
Similarly, if $T$ is invertible and $\tau(|T|^{-2})\cdot \tau(|x-\lambda|^{2})<1$, then $\lambda\notin \text{spec}(x+T)$. Moreover, we have 
	\[
	\frac{1}{\tau(|x+T-\lambda|^{-2})}=\frac{1}{\tau(|T|^{-2})}-\tau(|x-\lambda|^2).
	\]
\end{prop}
\begin{proof}
 Let $U$ be a Haar unitary element that is $*$-free from $\{x, T\}$.	Apply Lemma \ref{lemma:3.5} to $U(x-\lambda)+T$. 
\end{proof}

\begin{thm}
 Assume the following holds:
 \begin{enumerate}
 \item for any $\lambda$ such that $\tau(|T|^2)\cdot \tau(|x-\lambda|^{-2})< 1$, it follows that $\lambda\notin \text{spec}(x)$, 
 
 \item  $\text{spec}(T)=\text{supp}(\mu_T)$ (by Haagerup-Larsen, this means $\tau(|T|^{-2})=\infty$ or $\tau(|T|^{-2})<\infty$ and $T$ is invertible),
 \item for any $\lambda\in\mathbb{C}\backslash\overline{\Omega}$, we have either $\tau(|T|^2)\cdot \tau(|x-\lambda|^{-2})< 1$ or $\tau(|T|^{-2})\cdot \tau(|x-\lambda|^{2})<1$,
 \end{enumerate}
    then $\text{spec}(x+T)=\text{supp}(\mu_{x+T})$.
	In particular, if $\text{spec}(x)\subset \text{supp}(\mu_{x+T})$ and $\text{spec}(T)=\text{supp}(\mu_T)$, then 
	$\text{spec}(x+T)=\text{supp}(\mu_{x+T})$.
\end{thm}
\begin{proof}
We first note that 
\[
  \{\lambda: \tau(|T|^2)\cdot \tau(|x-\lambda|^{-2})< 1 \}\cap \{\lambda: \tau(|T|^{-2})\cdot \tau(|x-\lambda|^{2})<1\}=\emptyset.
\]
Indeed, by Cauchy-Schwarz inequality, we have 
\begin{align*}
 1\leq \tau(|T|^2)\cdot \tau(|T|^{-2})\cdot \tau(|x-\lambda|^{2}) \cdot \tau(|x-\lambda|^{-2}).
\end{align*}

  Under assumption (1) and (3), if $\lambda\in\mathbb{C}\backslash\overline{\Omega}$ and $\tau(|T|^2)\cdot \tau(|x-\lambda|^{-2})< 1$, then $\lambda\notin \text{spec}(x)$. Then by Proposition \ref{prop:direction-1}, $\lambda\notin \text{spec}(x+T)$. 
 Under assumption (2) and (3), if $\tau(|T|^{-2})\cdot \tau(|x-\lambda|^{2})<1$, then $\tau(|T|^{-2})<\infty$. Then (2) implies that $T$ must be invertible (otherwise $\text{supp}(\mu_T)\subsetneq \text{spec}(T)$ by \cite{HL2000}). By Proposition \ref{prop:direction-1}, $\lambda\notin \text{spec}(x+T)$. By Theorem \ref{thm:Brown-x+T}, the support of $\mu_{x+T}$ is the closure of $\Omega=\mathbb{C}\backslash(S\cup F_1\cup F_2)$.
It follows that $\text{spec}(x+T)$  is also contained in the closure of $\Omega$ and therefore $\text{spec}(x+T)=\text{supp}(\mu_{x+T})$. 
\end{proof}

Here is a partial converse of the above Proposition \ref{prop:direction-1}.

\begin{prop}{\cite[Lemma 2.6 and Lemma 2.7 and Corollary 2.8]{HoYinZh2025}}
	If $\lambda\notin \text{spec}(x+T)$ and $\tau(|T|^2)\cdot \tau(|x-\lambda|^{-2})\leq 1$ (equivalently $\lambda\in F_1$), then $\lambda\notin  \text{spec}(x)$. 
Similary, if $\lambda\notin \text{spec}(x+T)$ and $\tau(|T|^{-2})\cdot \tau(|x-\lambda|^{2})\leq 1$ (equivalently $\lambda\in F_2$), then $\lambda\notin  \text{spec}(T)$. 
\end{prop}

\noindent
{\bf Acknowledgments.} We thank Brian Hall for communications about his work \cite{HallHo2025spectrum}. Perales's research was supported in part by the AMS-Simons Travel Grant. Zhong's research was supported in part by NSF-LEAPS-MPS-2516951 and NSF CAREER Award DMS-2516950.

\noindent
{\bf AI Disclosure statement.} AI was not used in the preparation of this paper.

\end{document}